\documentclass[11pt,a4paper]{article}%
\usepackage{amsfonts}
\usepackage{amsmath}
\usepackage{amssymb}
\usepackage{geometry}
\usepackage{graphicx}%
\providecommand{\U}[1]{\protect\rule{.1in}{.1in}}
\newtheorem{theorem}{Theorem}
\newtheorem{lemma}{Lemma}
\newtheorem{proposition}[lemma]{Proposition}
\newtheorem{definition}[lemma]{Definition}
\newtheorem{remark}[lemma]{Remark}
\newenvironment{proof}[1][Proof]{\noindent\textbf{#1.} }{\hfill $\square$\medskip}
\begin{document}

\title{Is maximal monotonicity alone too weak to solve BSDEs in infinite
dimensions?\thanks{E-mails: aurel.rascanu@gmail.com (Aurel R\u{a}\c{s}canu),
eduard.rotenstein@uaic.ro (Eduard Rotenstein)\newline$\sharp$~corresponding
author}}
\author{Aurel R\u{a}\c{s}canu$^{a}$, Eduard Rotenstein$^{b,c,\sharp}$\medskip\\$^{a}${\small Octav Mayer Institute of Mathematics of the Romanian Academy,
Ia\c{s}i branch, }\\{\small Bd. Carol I no. 8, Romania}\\$^{b}${\small Faculty of Mathematics, "Alexandru Ioan Cuza" University of
Ia\c{s}i, }\\{\small 9 Carol I Blvd., Ia\c{s}i,} {\small Romania}\\$^{c}${\small Simion Stoilow Institute of Mathematics of the Romanian Academy,
}\\{\small 21 Calea Grivi\c{t}ei, Bucharest, Romania}}
\date{}
\maketitle

\begin{abstract}
We show that, in infinite dimensional Hilbert spaces, maximal monotonicity
alone does not guarantee the existence of solutions, neither strong nor of
Skorokhod type, for backward stochastic differential equations (BSDEs). On
$\ell^{2}(\mathbb{N}^{\ast},\mathbb{C})$, regarded as a real Hilbert space, we
construct two maximal monotone operators which are not subdifferentials. The
first one, $A$, is linear, single-valued and skew. The second one,
$\mathcal{A}=A+\partial I_{K}$, is multivalued, $K$ being the closed unit
ball. For a single bounded terminal value, taking all its values in both
domains, neither BSDE admits a solution. The only possible first component
lies, almost surely, outside both domains at every time $t<T$, and the
corresponding drift has infinite variation on every interval $[0,s]$, $0<s\leq
T$. Reflection on the unit sphere cannot remove this obstruction. We also give
a sufficient condition for existence and show that the integrability of $|AX|$
at the terminal value $X$ is not necessary.As a consequence, we settle an open
problem from a previous work of the authors: the convex functional built with
the Fitzpatrick function has infimum zero, which is not attained.

\end{abstract}



\section{Introduction}

Backward stochastic differential equations driven by the subdifferential of a
convex function are well understood. Existence and uniqueness were proved in
Pardoux, R\u{a}\c{s}canu \cite{PR1} in finite dimension and in Pardoux,
R\u{a}\c{s}canu \cite{PR2} in Hilbert spaces. For multivalued maximal monotone
operators, an existence result in finite dimension, under suitable
integrability conditions, was given in N'Zi, Ouknine \cite{NO}, by means of
Yosida approximations and of a backward Skorokhod problem. For a general
maximal monotone operator, the problem was reformulated in R\u{a}\c{s}canu,
Rotenstein \cite{RR} as the minimization of a convex functional built with the
Fitzpatrick function, and existence was left open. We show here that in
infinite dimension existence fails in general, even if the terminal value is
bounded and takes all its values in the domain of the operator. In
$\mathbb{R}^{d}$ the domain of a maximal monotone operator always has nonempty
interior relative to its closed affine hull (see Br\'{e}zis \cite{Br}). In our
examples, this fails. Indeed, since $\mathrm{Dom}(A)$ is a proper dense
subspace of $\mathbb{H}$, the closed affine hull of both domains is
$\mathbb{H}$, and both have empty interior.

For linear equations the distinction between mild and strong solutions is
classical (see Al-Hussein \cite{AH}). In our example the conditional mean of
the terminal variable leaves the domain, and the isometric group generated by
$-A$ cannot restore domain membership. We then show that adding the normal
cone of the unit ball does not restore existence. The second operator, defined
on the same space, is multivalued and the problem is a genuine inclusion.
Maximal monotonicity alone is therefore not sufficient. Strong solutions can
be recovered under additional assumptions, for instance when the operator is
the subdifferential of a convex function $\varphi$ and $\varphi\left(
\xi\right)  $ is integrable (see Pardoux, R\u{a}\c{s}canu \cite{PR1},
\cite{PR2}).

We work with a generalized notion of solution, of Skorokhod type, which is the
backward counterpart of Definition 2.1 in R\u{a}\c{s}canu, Rotenstein
\cite{RR} and contains the strong solutions defined below. The proof has two
ingredients. An $L^{1}$ comparison with truncated problems identifies the
first component of any solution. The drift has infinite variation, which is
incompatible with the definition.

\section{What non-existence means}

\subsection{Space setup and the concept of solution}

Let $\mathbb{H}$ and $H_{0}$ be separable real Hilbert spaces and $T>0$. Let
$B$ be a cylindrical Wiener process on $H_{0}$ with its augmented natural
filtration $(\mathcal{F}_{t})_{0\leq t\leq T}$. Fix a unit vector $e\in H_{0}$
and set $\beta_{t}=B_{t}(e)$. In particular, one may take $H_{0}=\mathbb{R}$
and $B=\beta$. We write $|Z_{t}|$ for the Hilbert--Schmidt norm of
$Z_{t}:H_{0}\rightarrow\mathbb{H}$ ($L_{2}(H_{0},\mathbb{H})$ is the space of
Hilbert--Schmidt operators from $H_{0}$ to $\mathbb{H}$).

Let $\mathcal{M}$ be a possibly multivalued operator on $\mathbb{H}$, that is
a map
\[
\mathcal{M}:\mathbb{H}\rightarrow2^{\mathbb{H}},\quad\text{with}%
\quad\mathrm{Dom}(\mathcal{M})=\{y\in\mathbb{H}:\mathcal{M}(y)\neq
\emptyset\}.
\]
It is monotone if $\langle y^{\ast}-z^{\ast},y-z\rangle\geq0,$ for all
$y,z\in\mathrm{Dom}(\mathcal{M})$, $y^{\ast}\in\mathcal{M}(y)$, $z^{\ast}%
\in\mathcal{M}(z)$, and maximal monotone if its graph is not properly
contained in the graph of another monotone operator. If $\mathcal{M}(y)$ has
exactly one element for every $y\in\mathrm{Dom}(\mathcal{M})$, then
$\mathcal{M}$ is single-valued and we regard it as a map $\mathcal{M}%
:\mathrm{Dom}(\mathcal{M})\subset\mathbb{H}\rightarrow\mathbb{H}$.

Assume that $\mathcal{M}$ is maximal monotone and let $\xi:\Omega
\rightarrow\mathbb{H}$ be a square integrable, $\mathcal{F}_{T}$-measurable
random variable with values in $\overline{\mathrm{Dom}(\mathcal{M})}$. We
consider the inclusion%
\begin{equation}
-dY_{t}+\mathcal{M}(Y_{t})dt\ni-Z_{t}dB_{t},\quad\quad Y_{T}=\xi. \label{gen}%
\end{equation}

\begin{definition}
\label{def}A solution of Eq.(\ref{gen}) is a triple $(Y,H,Z)$ of progressively
measurable processes%
\[
Y:\Omega\times\lbrack0,T]\rightarrow\mathbb{H},\quad H:\Omega\times
\lbrack0,T]\rightarrow\mathbb{H},\quad Z:\Omega\times\lbrack0,T]\rightarrow
L_{2}(H_{0},\mathbb{H}),
\]
such that

\begin{enumerate}
\item[(i)] $Y$ is continuous and $\mathbb{E}\left[  \sup_{0\leq t\leq
T}\left\vert Y_{t}\right\vert \right]  <+\infty$.

\item[(ii)] $H$ is continuous, $H_{0}=0$, and almost every path of $H$ has
bounded variation on $[0,T]$. Moreover $\int_{0}^{T}\left\vert Z_{t}%
\right\vert ^{2}\,dt<\infty$ almost surely.

\item[(iii)] Almost surely, $Y_{t}\in\overline{\mathrm{Dom}(\mathcal{M})},$
for all $t\in\lbrack0,T]$, and
\begin{equation}
\int_{s}^{t}\left\langle Y_{r}-x,\,dH_{r}-z\,dr\right\rangle \geq
0,\quad\text{for all }(x,z)\in\mathcal{M}\quad\text{and all }0\leq s\leq t\leq
T. \label{skor}%
\end{equation}

\item[(iv)] Almost surely, for all $t\in\lbrack0,T]$,
\[
Y_{t}+H_{T}-H_{t}=\xi-\int_{t}^{T}Z_{s}\,dB_{s}.
\]

\end{enumerate}
\end{definition}

The integral from (\ref{skor}) is a Riemann--Stieltjes integral. Condition
(iii) is the backward counterpart for R\u{a}\c{s}canu, Rotenstein
\cite[Definition 2.1-(8)]{RR}. It expresses that $dH_{t}\in\mathcal{M}%
(Y_{t})dt$, in the sense of measures, the measure $dH$ being allowed to have a
part which is singular with respect to $dt$. Subtracting the identity at time
zero from that at time $t$ gives%
\begin{equation}
Y_{t}=Y_{0}+H_{t}+\int_{0}^{t}Z_{s}dB_{s}. \label{fwd}%
\end{equation}

\begin{definition}
\label{strong} We say that a solution $(Y,H,Z)$ of Eq.(\ref{gen}) is strong if
$H_{t}=\int_{0}^{t}h_{s}ds$, where $h$ is progressively measurable with
$\int_{0}^{T}|h_{s}|ds<\infty$ almost surely, and $Y_{t}\in\mathrm{Dom}%
(\mathcal{M})$, with $h_{t}\in\mathcal{M}(Y_{t}),$ for $d\mathbb{P}\otimes
dt$-almost all $(\omega,t)$.
\end{definition}

For an absolutely continuous drift with the stated graph membership,
monotonicity gives (\ref{skor}) by integration. Conversely, if the paths of
$H$ are almost surely absolutely continuous, a progressive density is obtained
by taking the limit of $m(H_{t}-H_{(t-1/m)\vee0}),$ as $m\rightarrow\infty$
wherever it exists, and zero elsewhere. The differentiation theorem for
Hilbert-valued integrals identifies this limit a.e. On each admissible path,
apply (\ref{skor}) to a countable dense subset of the graph, which is
separable in $\mathbb{H}\times\mathbb{H}$. Differentiation gives $\left\langle
Y_{r}-x,h_{r}-z\right\rangle \geq0$ outside a common null set of times for all
pairs in that subset. Continuity in $(x,z)$ extends the inequality to the
whole graph. Maximality yields $h_{r}\in\mathcal{M}(Y_{r})$. Fubini's theorem
now gives the required product almost everywhere. Consequently, absolute
continuity characterizes strong solutions among the solutions of Definition
\ref{def}.

Within our notation, Definition 2.16 from R\u{a}\c{s}canu, Rotenstein
\cite{RR} requires $\mathbb{E}\left[  \sup_{t\leq T}\left\vert Y_{t}%
\right\vert ^{2}\right]  <\infty$ and $\mathbb{E}\left[  \int_{0}^{T}\left(
|h_{s}|^{2}+|Z_{s}|^{2}\right)  ds\right]  <\infty.$ The role of the process
$H$ from \cite{RR} is played by our density $h$. Cauchy--Schwarz gives (i) and
(ii) for the corresponding triple $(Y,\int_{0}^{\cdot}h_{s}\,ds,Z)$. The graph
condition gives (\ref{skor}), and continuity extends membership in the closed
set $\overline{\mathrm{Dom}(\mathcal{M})}$ from almost every time to all
times. Hence, if (\ref{gen}) has no solution in the sense of Definition
\ref{def}, then it has no solution in the sense of R\u{a}\c{s}canu, Rotenstein
\cite[Definition 2.16]{RR}.

\subsection{The terminal value}

We work on the following real Hilbert space, written in complex coordinates,%
\[
\mathbb{H}:=\ell^{2}(\mathbb{N}^{\ast},\mathbb{C}),\quad\quad\left\langle
y,z\right\rangle =\mathrm{Re}\sum_{n\geq1}y_{n}\overline{z_{n}},\quad
\quad|y|^{2}=\sum_{n\geq1}\left\vert y_{n}\right\vert ^{2}.
\]
Writing $y_{n}=a_{n}+ib_{n}$ identifies this space isometrically with
$\ell^{2}(\mathbb{N}^{\ast},\mathbb{R}^{2})$. Multiplication by $i$ is a
rotation by $\pi/2$,%
\[
i(a+ib)=-b+ia\quad\longleftrightarrow\quad%
\begin{pmatrix}
0 & -1\\
1 & 0
\end{pmatrix}%
\begin{pmatrix}
a\\
b
\end{pmatrix}
.
\]
For $v\in\mathbb{C}$ we have $\left\vert iv\right\vert =\left\vert
v\right\vert $ and $\left\langle iv,v\right\rangle =\mathrm{Re}\left(
i|v|^{2}\right)  =0$. All stochastic integrals and adjoints are taken over the
reals. Let%
\[
\ell_{n}:=\frac{c}{n^{3/2}},\quad\quad\text{with }c=\frac{1}{\zeta
(3/2)}\approx0.383,\quad\quad\text{so that}\quad\sum_{n\geq1}\ell_{n}=1,
\]
where $\zeta(s):=\sum_{n\geq1}n^{-s}$, $s>1$, is the Riemann zeta function.
Thus $\zeta(3/2)=\sum_{n\geq1}n^{-3/2}\approx2.612$.

Let $(I_{n})_{n\geq1}$ be disjoint intervals contained in $[0,1]$, with
lengths $\ell_{n}$. For instance, with $a_{0}=0$ and $a_{n}=\sum_{j=1}^{n}%
\ell_{j}$, take $I_{n}=[a_{n-1},a_{n})$. These intervals form a partition of
$[0,1)$. The half-open convention removes any ambiguity at common endpoints.
Only two properties of $(\ell_{n})_{n}$ are needed, namely $\sum_{n}\ell
_{n}\leq1$ and $\sum_{n}n^{2}\ell_{n}^{2}=+\infty$. Any choice $\ell
_{n}=c\,n^{-\alpha},$ with $1<\alpha\leq3/2$ and $0<c\leq1/\zeta(\alpha)$ can
be used, since $n^{2}\ell_{n}^{2}=c^{2}n^{2-2\alpha}$ and $2-2\alpha\geq-1$.

Let $\mathbf{u}_{n}\in\mathbb{H}$ be the sequence whose $n$-th component is
$1$ and whose other components are zero. The terminal value is defined as
follows:%
\begin{equation}
\xi:=\sum_{n\geq1}\mathbf{1}_{\{\beta_{T}\in I_{n}\}}\mathbf{u}_{n}.
\label{xi}%
\end{equation}
At most one term of the sum is nonzero, so $\left\vert \xi\right\vert \leq1$.
The finite partial sums are measurable and converge pointwise in $\mathbb{H}$,
so $\xi$ is strongly measurable and belongs to $L^{2}$. For $t<T$, the
increment $\beta_{T}-\beta_{t}\sim N(0,T-t)$ is independent of $\mathcal{F}%
_{t}$. Translating its density by the known value $\beta_{t}$ gives the
conditional probabilities
\begin{equation}
p_{t}^{n}:=\mathbb{P}\left(  \beta_{T}\in I_{n}~|~\mathcal{F}_{t}\right)
=\int_{I_{n}}\frac{1}{\sqrt{2\pi(T-t)}}\exp\left(  -\frac{(x-\beta_{t})^{2}%
}{2(T-t)}\right)  dx,\quad t<T, \label{p}%
\end{equation}
which will play the main role. The right-hand side is continuous in $t<T$, and
we always use this version. Summing the integrals over our disjoint intervals
gives, on each continuous Brownian trajectory,%
\[
0<\sum_{n\geq1}p_{t}^{n}\leq%
%TCIMACRO{\dint _{0}^{1}}%
%BeginExpansion
{\displaystyle\int_{0}^{1}}
%EndExpansion
\frac{\exp\left(  -\left(  x-\beta_{t}\right)  ^{2}/(2(T-t))\right)  }%
{\sqrt{2\pi(T-t)}}dx<1,\quad t<T.
\]
The last inequality is strict because the Gaussian density is positive outside
$[0,1]$. Consequently, $\sum_{n\geq1}p_{t}^{n}\mathbf{u}_{n}$ converges
absolutely in $\mathbb{H}$. It is a version of $\mathbb{E}[\xi\mid
\mathcal{F}_{t}]$, as is seen by applying each bounded coordinate projection
to the conditional expectation.

\begin{lemma}
\label{div} Almost surely, for every $t\in\lbrack0,T)$,
\[
\sum_{n\geq1}n^{2}(p_{t}^{n})^{2}=\infty.
\]

\end{lemma}

\begin{proof}
For $x\in\lbrack0,1]$ we have $\left\vert x-\beta_{t}\right\vert
\leq1+\left\vert \beta_{t}\right\vert $. Hence $p_{t}^{n}\geq\kappa_{t}%
\ell_{n}~$, for all $n$, where%
\[
\kappa_{t}:=\frac{1}{\sqrt{2\pi(T-t)}}\exp\left(  -\frac{(1+\left\vert
\beta_{t}\right\vert )^{2}}{2(T-t)}\right)  >0
\]
does not depend on $n$. Therefore
\[%
%TCIMACRO{\dsum _{n\geq1}}%
%BeginExpansion
{\displaystyle\sum_{n\geq1}}
%EndExpansion
n^{2}(p_{t}^{n})^{2}\geq\kappa_{t}^{2}\sum_{n\geq1}n^{2}\ell_{n}^{2}%
=c^{2}\kappa_{t}^{2}\sum_{n\geq1}\frac{1}{n}=+\infty.
\]
The computation is deterministic once a continuous path of $\beta$ is fixed.
The same path works for every $t<T$, even though $\kappa_{t}$ need not stay
bounded away from zero as $t$ approaches $T$. The proof is now complete.\hfill
\end{proof}

\subsection{A single-valued operator}

Define the linear unbounded single-valued operator $A$ by:%
\begin{equation}
A:\mathrm{Dom}(A)\subset\mathbb{H}\rightarrow\mathbb{H},\quad\quad
Ay=(Ay)_{n}=\left(  i\,n\,y_{n}\right)  _{n}, \label{A}%
\end{equation}
with the domain%
\begin{equation}
\mathrm{Dom}(A)=\left\{  y\in\mathbb{H}:\sum_{n\geq1}n^{2}|y_{n}|^{2}%
<\infty\right\}  . \label{DA}%
\end{equation}
In real coordinates, $A$ rotates the $n$-th component by $\pi/2$ and
multiplies it by $n$. Every $\mathbf{u}_{n}$ belongs to $\mathrm{Dom}(A)$, and
so does $0$, hence $\xi(\omega)\in\mathrm{Dom}(A),$ for every $\omega$.

\begin{proposition}
\label{propA} The operator $A$ is single-valued, maximal monotone and densely
defined. It is not a subdifferential.
\end{proposition}

\begin{proof}
The weighted summability condition is precisely the requirement that
$Ay=(i\,n\,y_{n})_{n}\in\mathbb{H}$, since $\left\vert iv\right\vert
=\left\vert v\right\vert $. It defines a vector space on which the coordinate
formula specifies a unique image. Truncating any $y\in\mathbb{H}$ after $N$
coordinates ($y^{(N)}:=(y_{1},\dots,y_{N},0,0,\dots)$) gives an error%
\[
\left\vert y-y^{(N)}\right\vert ^{2}=\sum_{n>N}|y_{n}|^{2}\rightarrow
0,\quad\quad N\rightarrow\infty.
\]
The domain contains all finite sequences, so it is dense. For $y\in
\mathrm{Dom}(A)$,%
\begin{equation}
\left\langle Ay,y\right\rangle =\sum_{n\geq1}n\left\langle iy_{n}%
,y_{n}\right\rangle =0, \label{skew}%
\end{equation}
where each term vanishes since $\left\langle iv,v\right\rangle =0$. Applying
(\ref{skew}) to $y-x$ gives $\langle Ay-Ax,y-x\rangle=0,$ $\forall
y,x\in\mathrm{Dom}(A)$, which implies monotonicity of $A$.

We prove now that $I+A$ is a surjective operator. Let $z\in\mathbb{H}$. The
equation $y+Ay=z$ is solved by%
\[
y_{n}=\frac{z_{n}}{1+in}=\frac{1-in}{1+n^{2}}z_{n},\quad\text{with}\quad
|y_{n}|=\frac{|z_{n}|}{\sqrt{1+n^{2}}},
\]
since $|1+in|^{2}=1+n^{2}$. Thus $n\left\vert y_{n}\right\vert \leq\left\vert
z_{n}\right\vert $ and $y\in\mathrm{Dom}(A)$. By Minty's theorem, $A$ is
maximal monotone.

Every subdifferential is cyclically monotone. Let, for $k=0,...,4,$ $y^{k}%
\in\mathrm{Dom}(A),$ have first component $\frac{1}{2}i^{k}$ and all other
components zero. Since $i^{4}=1$, $y^{4}=y^{0}$. Suppose now, by
contradiction, that $A=\partial\varphi$, with $\varphi:\mathbb{H}%
\rightarrow(-\infty,\infty]$ a proper convex lower semicontinuous function.
Then, for $h_{k}:=Ay^{k}\in\partial\varphi\left(  y^{k}\right)  $, we have:%
\[
\left\langle h_{k},y^{k+1}-y^{k}\right\rangle \leq\varphi\left(
y^{k+1}\right)  -\varphi\left(  y^{k}\right)  ,\quad k=0,...,3.
\]
Moreover $Ay^{k}=y^{k+1}$ for $0\leq k\leq3$, so by (\ref{skew}),%
\begin{equation}
\sum_{k=0}^{3}\left\langle Ay^{k},y^{k+1}-y^{k}\right\rangle =\sum_{k=0}%
^{3}\left\vert y^{k+1}\right\vert ^{2}=1>0. \label{cycle}%
\end{equation}
Cyclic monotonicity would require a nonpositive sum. Hence $A$ is not a
subdifferential.\hfill
\end{proof}

\subsection{A multivalued operator}

Let $K=\{y\in\mathbb{H}:\left\vert y\right\vert \leq1\}$ and let
$I_{K}:\mathbb{H}\rightarrow\lbrack0,+\infty]$ be its convexity indicator
function, which is equal to $0$ on $K$ and to $+\infty$ outside $K$. Define
the multivalued operator:%
\begin{equation}
\mathcal{A}:\mathbb{H}\rightarrow2^{\mathbb{H}},\quad\quad\mathcal{A}%
:=A+\partial I_{K},\quad\quad\mathrm{Dom}(\mathcal{A})=\mathrm{Dom}(A)\cap K.
\label{AA}%
\end{equation}
Explicitly,%
\begin{equation}
\mathcal{A}(y)=%
\begin{cases}
\{Ay\}, & y\in\mathrm{Dom}(A),\ \left\vert y\right\vert <1,\smallskip\\
\{Ay+\lambda y:\lambda\geq0\}, & y\in\mathrm{Dom}(A),\ \left\vert y\right\vert
=1,\smallskip\\
\emptyset, & \text{otherwise}.
\end{cases}
\label{explicit}%
\end{equation}
At each point of norm one in $\mathrm{Dom}(A)$ the value of $\mathcal{A}$ is a
half-line. In particular, every possible value of $\xi$, including zero,
belongs to $\mathrm{Dom}(\mathcal{A})\subset\mathrm{Dom}(A)$. This is stronger
than asked in R\u{a}\c{s}canu, Rotenstein \cite[p.125, assumption (ii), below
$\left(  21\right)  $]{RR}, which requires square integrability in
$\mathbb{H}$ and values in the closure of the domain. Here $\overline
{\mathrm{Dom}(A)}=\mathbb{H}$ and $\overline{\mathrm{Dom}(\mathcal{A})}=K$,
since truncations preserve the norm bound defining $K$. See also Remark
\ref{sharp}.

\begin{proposition}
\label{propAA} The operator $\mathcal{A}$ is multivalued and maximal monotone.
It is not a subdifferential.
\end{proposition}

\begin{proof}
$A$ and $\partial I_{K}$ are maximal monotone, and $0\in\mathrm{Dom}%
(A)\cap\mathrm{int}\,\mathrm{Dom}(\partial I_{K})$. By Rockafellar's theorem
\cite{Ro} the sum is also a maximal monotone operator. The points $y^{k}$ in
(\ref{cycle}) have their norm $1/2$, so $\mathcal{A}(y^{k})=\{Ay^{k}\}$, and
(\ref{cycle}) shows that $\mathcal{A}$ is not cyclically monotone. The
conclusion follows.\hfill
\end{proof}

\section{Main results}

\begin{theorem}
\label{T1} Let $A$ be the operator (\ref{A}) and $\xi$ the terminal value
(\ref{xi}). The (single-valued) BSDE
\begin{equation}
-dY_{t}+AY_{t}dt=-Z_{t}dB_{t},\quad\quad Y_{T}=\xi, \label{eq1}%
\end{equation}
has no solution, in the sense of Definition \ref{def}. In particular, it has
no strong solution, in the sense of Definition \ref{strong}.
\end{theorem}

\begin{theorem}
\label{T2} Let $\mathcal{A}$ be the operator (\ref{AA}) and $\xi$ the terminal
value (\ref{xi}). The (multivalued) BSDE
\begin{equation}
-dY_{t}+\mathcal{A}(Y_{t})dt\ni-Z_{t}dB_{t},\qquad Y_{T}=\xi, \label{eq2}%
\end{equation}
has no solution in the sense of Definition \ref{def}. In particular, it has no
strong solution, in the sense of Definition \ref{strong}.
\end{theorem}

\begin{remark}
\label{reflection} If $(Y,H,Z)$ were a strong solution of (\ref{eq2}), with
density $h$, then by (\ref{skew}) and (\ref{explicit}) we have $h_{t}%
=AY_{t}+\lambda_{t}Y_{t}$, and, therefore, (\ref{eq2}) is the equation
reflected in the ball $K$,%
\[
dY_{t}=AY_{t}dt+\lambda_{t}Y_{t}dt+Z_{t}\,dB_{t},\quad\lambda_{t}=\left\langle
h_{t},Y_{t}\right\rangle \geq0,\quad\lambda_{t}\mathbf{1}_{\{\left\vert
Y_{t}\right\vert <1\}}=0.
\]
For the generalized formulation, fix a path satisfying Definition
\ref{def}-(iii). The Lebesgue decomposition and the Radon--Nikodym theorem for
Hilbert-valued measures give
\[
dH=hdt+\nu d\rho,\quad\quad\rho\perp dt,\quad\quad|\nu|=1,\quad\rho-a.e.,
\]
where $\rho$ is the total variation measure of the singular part. For each
graph pair $(x,z)$, (\ref{skor}) makes the scalar measure $\left\langle
Y-x,dH-zdt\right\rangle $ nonnegative. The two singular parts are therefore
nonnegative separately. As above, a countable dense subset and continuity in
the graph variables yield, simultaneously,%
\[
h_{t}\in\mathcal{M}(Y_{t})\quad dt-a.e.,\quad\quad\langle\nu_{t}%
,Y_{t}-x\rangle\geq0,\quad\text{for all }x\in\overline{\mathrm{Dom}%
(\mathcal{M})}\quad\rho-a.e.
\]
The first assertion uses maximality. For $A$ the second would force $\nu
_{t}=0$ almost everywhere with respect to $\rho$, hence $\rho=0$. For
$\mathcal{A}$ it gives $\nu_{t}\in\partial I_{K}(Y_{t})$, so $\left\vert
Y_{t}\right\vert =1$ and $\nu_{t}=Y_{t},$ for $\rho$-almost every $t$. Thus
the singular term is $Y_{t}d\rho_{t}$, with the measure $\rho$ given by the
sphere contact times.
\end{remark}

The first assertion on $h$ shows why domain membership almost everywhere
matters, even for generalized solutions. We also give a direct variation
argument that does not require this decomposition. In what follows, by
$\mathcal{M}$ we refer to $A$ or $\mathcal{A}$, according to the situation
discussed. We first construct, in the following lemma a sequence of truncated problems.

\begin{lemma}
\label{trunc} For $N\geq1$ let
\[
\xi^{N}:=\sum_{n=1}^{N}\mathbf{1}_{\{\beta_{T}\in I_{n}\}}\mathbf{u}_{n}%
,\quad\quad q_{t}^{n}:=\mathbb{E}\left[  \mathbf{1}_{\{\beta_{T}\in I_{n}%
\}}~|~\mathcal{F}_{t}\right]  ,
\]
where $q^{n}$ is the continuous version of this martingale, and let $Y^{(N)}$
have the components
\[
Y_{t}^{(N),n}:=e^{-in(T-t)}q_{t}^{n},\quad\text{for }n\leq N,\quad
\text{and}\quad Y_{t}^{(N),n}=0,\quad\text{for }n>N.
\]
Then $Y^{(N)}$ is continuous on $[0,T]$, $\left\vert Y_{t}^{(N)}\right\vert
\leq1$ and $Y_{t}^{(N)}\in\mathrm{Dom}(A)\cap K,$ for all $t$. The process
$h^{(N)}=AY^{(N)}$ is continuous, $\left\vert h_{t}^{(N)}\right\vert \leq N$,
and
\begin{equation}
h_{t}^{(N)}=AY_{t}^{(N)},\quad\quad h_{t}^{(N)}\in\mathcal{A}(Y_{t}%
^{(N)}),\quad\quad t\in\lbrack0,T]. \label{HN}%
\end{equation}
Moreover, there exists $Z^{(N)},$ with $\mathbb{E}\int_{0}^{T}\left\vert
Z_{s}^{(N)}\right\vert ^{2}ds\leq1$ such that
\[
dY_{t}^{(N)}=h_{t}^{(N)}dt+Z_{t}^{(N)}dB_{t},\quad\quad\text{and}\quad\quad
Y_{T}^{(N)}=\xi^{N}.
\]
Finally, almost surely $q_{t}^{n}=p_{t}^{n},$ for all $n$ and all $t<T$.
\end{lemma}

\begin{proof}
By Brownian martingale representation, there is an integrand $V^{n}$ such that%
\[
q_{t}^{n}=q_{0}^{n}+%
%TCIMACRO{\dint _{0}^{t}}%
%BeginExpansion
{\displaystyle\int_{0}^{t}}
%EndExpansion
V_{s}^{n}dB_{s},\quad\text{and}\quad\mathbb{E}\left[  \int_{0}^{T}\left\vert
V_{s}^{n}\right\vert ^{2}ds\right]  =\mathbb{E}\left\vert q_{T}^{n}-q_{0}%
^{n}\right\vert ^{2}\leq\mathbb{P}(\beta_{T}\in I_{n}).
\]
Both $q_{t}^{n}$ and $p_{t}^{n}$ are continuous on $[0,T)$ and equal almost
surely at each rational $t$, hence almost surely for all $n$ and $t<T$. Since
$\frac{d}{dt}e^{-in(T-t)}=ine^{-in(T-t)}$, the product rule for $e^{-in(T-t)}%
q_{t}^{n}$ gives%
\[
\text{the drift:}\quad in\,Y_{t}^{(N),n}\quad\quad\text{and the diffusion:}%
\quad e^{-in(T-t)}V_{t}^{n},\quad\text{for }n\leq N.
\]
Taking the above diffusion coefficients for $n\leq N$ and zeros for $n>N$ we
obtain the process $Z^{(N)}$. Since $\left\vert e^{-in(T-t)}\right\vert =1$,
the coordinates being orthogonal and the intervals disjoint, we get%
\[
\mathbb{E}\left[
%TCIMACRO{\dint _{0}^{T}}%
%BeginExpansion
{\displaystyle\int_{0}^{T}}
%EndExpansion
\left\vert Z_{s}^{(N)}\right\vert ^{2}ds\right]  =\sum_{n=1}^{N}%
\mathbb{E}\left[
%TCIMACRO{\dint _{0}^{T}}%
%BeginExpansion
{\displaystyle\int_{0}^{T}}
%EndExpansion
\left\vert V_{s}^{n}\right\vert ^{2}ds\right]  \leq1.
\]
Since $e^{-in(T-t)}=1,$ at $t=T$, we obtain our equation. The intervals being
disjoint, $\sum_{n\leq N}q_{t}^{n}=\mathbb{P}\left(  \beta_{T}\in
\bigcup_{n\leq N}I_{n}~|~\mathcal{F}_{t}\right)  \leq1$ for all $t$, almost
surely, hence%
\[
|Y_{t}^{(N)}|^{2}=\sum_{n=1}^{N}\left(  q_{t}^{n}\right)  ^{2}\leq\left(
\sum_{n=1}^{N}q_{t}^{n}\right)  ^{2}\leq1\quad\quad t<T.
\]
Therefore, $Y^{(N)}$ takes values in $\mathrm{Dom}(A)\cap K$, and $\left\vert
h_{t}^{(N)}\right\vert \leq N\left\vert Y_{t}^{(N)}\right\vert \leq N$.

The first relation in (\ref{HN}) is the definition of $h^{(N)}$, and the
second follows since $0\in\partial I_{K}(y),$ for all $y\in K$. Define
$H_{t}^{(N)}:=\int_{0}^{t}h_{s}^{(N)}\,ds$. Then $\left(  Y^{(N)}%
,H^{(N)},Z^{(N)}\right)  $ is a strong solution for both truncated problems.
The density $h^{(N)}$ and the integrand $Z^{(N)}$ also satisfy the square
integrability requirements from R\u{a}\c{s}canu, Rotenstein \cite{RR}.\hfill
\end{proof}

We advance now by considering both equations, the single-valued and the
multivalued one and obtain an identification result for their solutions.

\begin{lemma}
\label{ident} Let $(Y,H,Z)$ be a solution of Eq.(\ref{eq1}) or of
Eq.(\ref{eq2}), in the sense of Definition \ref{def}. Then, almost surely,%
\begin{equation}
Y_{t}^{n}=p_{t}^{n}e^{-in(T-t)}\quad\quad\text{and}\quad\quad\left\vert
Y_{t}^{n}\right\vert =p_{t}^{n},\quad\quad\text{for }n\geq1,\ \forall0\leq
t<T. \label{formula}%
\end{equation}
In real coordinates, $Y_{t}^{n}=p_{t}^{n}(\cos(n(T-t)),\,-\sin(n(T-t)))^{\top
}$.
\end{lemma}

\begin{proof}
Look first at the\textbf{ }monotonicity along the truncated solutions given by
Lemma \ref{trunc}. Fix $N\in\mathbb{N}$ and define $D:=Y-Y^{(N)}$,
$W:=Z-Z^{(N)}$. We first prove that, almost surely,%
\begin{equation}
\int_{s}^{t}\left\langle D_{r},dH_{r}-h_{r}^{(N)}dr\right\rangle \geq
0,\quad\quad\forall0\leq s\leq t\leq T. \label{mon}%
\end{equation}
Let us work on the common event of probability one, that is where (\ref{HN})
holds for every time, (\ref{skor}) holds and $H$ has bounded variation. Since
(\ref{skor}) holds there for every graph pair, the pair may be chosen after
fixing the path.

Let $\delta$ be the mesh of a partition $s=t_{0}<t_{1}<\dots<t_{m}=t$.
According to (\ref{HN}), $\left(  Y_{t_{k}}^{(N)},h_{t_{k}}^{(N)}\right)
\in\mathcal{M}$, and (\ref{skor}) applied on $[t_{k},t_{k+1}]$ with
$(x,z)=\left(  Y_{t_{k}}^{(N)},h_{t_{k}}^{(N)}\right)  $ gives, after
summation,%
\begin{equation}
\sum_{k=0}^{m-1}\int_{t_{k}}^{t_{k+1}}\left\langle Y_{r}-Y_{t_{k}}%
^{(N)},dH_{r}-h_{t_{k}}^{(N)}dr\right\rangle \geq0. \label{summation}%
\end{equation}
Consider $\mathbf{m}_{X}(\delta)$ the modulus of continuity of $X$ on this
path. Subtract the integral in (\ref{mon}) from the sum (\ref{summation}) and
take the absolute values and we obtain the bound:%
\[
\mathbf{m}_{Y^{(N)}}(\delta)\left(  \mathrm{Var}_{[0,T]}(H)+T\sup_{r}%
|h_{r}^{(N)}|\right)  +T\sup_{r}|D_{r}|\,\mathbf{m}_{h^{(N)}}(\delta).
\]
It tends to zero by uniform continuity, proving (\ref{mon}). Therefore,
$\mu(dr)=\langle D_{r},dH_{r}-h_{r}^{(N)}dr\rangle$ is a nonnegative measure,
since its cumulative function is nondecreasing.$\smallskip$

We obtain now an $L^{1}$ estimate for the difference $Y_{t}^{n}-p_{t}%
^{n}e^{-in(T-t)}.$ In order to do this, we first observe that, by (\ref{fwd})
and Lemma \ref{trunc}, we have%
\[
D_{t}=D_{0}+H_{t}-\int_{0}^{t}h_{r}^{(N)}dr+\int_{0}^{t}W_{r}dB_{r}.
\]
For $0<\varepsilon\leq1$ let $f_{\varepsilon}(x):=(\varepsilon+|x|^{2})^{1/2}%
$. Then $\nabla f_{\varepsilon}(x)=x/f_{\varepsilon}(x)$, and
\[
D^{2}f_{\varepsilon}(x)[v,v]=\frac{(\varepsilon+|x|^{2})|v|^{2}-\langle
x,v\rangle^{2}}{(\varepsilon+|x|^{2})^{3/2}}\geq0.
\]
It\^{o}'s formula on the real Hilbert space gives
\[
f_{\varepsilon}(D_{t})=f_{\varepsilon}(D_{0})+\int_{0}^{t}\frac{\mu
(dr)}{f_{\varepsilon}(D_{r})}+\frac{1}{2}\int_{0}^{t}\mathrm{Tr}\left[
D^{2}f_{\varepsilon}(D_{r})W_{r}W_{r}^{\ast}\right]  dr+L_{t},
\]
where $L_{t}=\int_{0}^{t}\langle\nabla f_{\varepsilon}(D_{r}),W_{r}%
dB_{r}\rangle$. Both finite variation terms are nondecreasing due to convexity
and the first part of this lemma. Since $\left\vert \nabla f_{\varepsilon
}\right\vert \leq1$, the stops%
\[
\sigma_{k}:=\inf\left\{  u:\int_{0}^{u}|W_{r}|^{2}\,dr\geq k\right\}  \wedge
T
\]
give $[L]_{\sigma_{k}}\leq k$, so the stopped martingale is square integrable.
Drop now the nonnegative increments between $t\wedge\sigma_{k}$ and
$\sigma_{k}$ and we obtain%
\[
f_{\varepsilon}(D_{t\wedge\sigma_{k}})\leq f_{\varepsilon}(D_{\sigma_{k}%
})-L_{\sigma_{k}}+L_{t\wedge\sigma_{k}}.
\]
Take the expectation and the last two terms from the inequality above cancel.
By Definition \ref{def}-(ii) and the square integrability of $Z^{\left(
N\right)  }$, we have $\sigma_{k}\nearrow T,$ almost surely as $k\rightarrow
\infty.$ The bound $f_{\varepsilon}(D_{r})\leq2+\sup_{u\leq T}|Y_{u}|$ is
integrable by Definition \ref{def}-(i). We can apply now twice the dominated
convergence theorem, first as $k\rightarrow\infty,$ and then as $\varepsilon
\searrow0$ and we obtain%
\begin{equation}
\mathbb{E}\left[  \left\vert Y_{t}-Y_{t}^{(N)}\right\vert \right]
\leq\mathbb{E}\left[  \left\vert \xi-\xi^{N}\right\vert \right]
=\mathbb{P}\left(  \beta_{T}\in\bigcup_{j>N}I_{j}\right)  ,\qquad0\leq t\leq
T. \label{comp}%
\end{equation}
The equality holds because $|\xi-\xi^{N}|$ is the indicator of the tail union,
the intervals being disjoint and $\left\vert \mathbf{u}_{j}\right\vert
=1$.$\smallskip$

Finally, the right-hand side of (\ref{comp}) tends to $0$, as $N\rightarrow
\infty$. Fix $n$ and $t<T$. For all $N\geq n$ the projection onto the $n$-th
coordinate is a contraction, and Lemma \ref{trunc} gives%
\[
\mathbb{E}\left[  \left\vert Y_{t}^{n}-p_{t}^{n}e^{-in(T-t)}\right\vert
\right]  \leq\mathbb{E}\left[  \left\vert Y_{t}-Y_{t}^{(N)}\right\vert
\right]  \leq\mathbb{P}\left(  \beta_{T}\in\bigcup_{j>N}I_{j}\right)  .
\]
The left side is independent of $N$, hence is zero.

In order to obtain the conclusion, let us intersect the events of equality for
all $n$ and all rational $t\in\lbrack0,T),$ with the event of continuity of
$Y$ and $\beta$. Continuity of both sides extends (\ref{formula}) to all $t<T$
on this event of probability one.\hfill
\end{proof}

With the above auxiliary lemmas, we can advance to the proofs of our main results.

\begin{proof}
[Proof of Theorem \ref{T1} and Theorem \ref{T2}]Assume that $(Y,H,Z)$ is a
solution of Eq.(\ref{eq1}) or of Eq.(\ref{eq2}).

By Lemma \ref{ident} and Lemma \ref{trunc}, $Y_{t}^{n}=e^{-in(T-t)}q_{t}%
^{n}~,$ for $t<T$, and also at $t=T$, both sides being continuous. As in the
proof of Lemma \ref{trunc},%
\[
Y_{t}^{n}=Y_{0}^{n}+\int_{0}^{t}inY_{r}^{n}dr+\int_{0}^{t}e^{-in(T-r)}%
V_{r}^{n}dB_{r}.
\]
The coordinate projection $P_{n}y=y_{n}$ is bounded, so it commutes with the
integrals, and (\ref{fwd}) gives $Y_{t}^{n}=Y_{0}^{n}+H_{t}^{n}+\int_{0}%
^{t}Z_{r}^{n}dB_{r}$, where $H^{n}=P_{n}H$ is continuous, of bounded variation
and $H_{0}^{n}=0$. A continuous local martingale of bounded variation has zero
quadratic variation and is constant. Applying this to the difference of the
two martingale terms, which starts at zero, and intersecting the resulting
events over the countably many coordinates, we obtain, almost surely,%
\[
H_{t}^{n}=\int_{0}^{t}inY_{r}^{n}dr,\quad\quad\forall n\geq1,\ \forall
t\in\lbrack0,T].
\]
However, there is no solution, since the drift has infinite variation. Indeed,
let us situate again on the common event of probability one established above
and in Lemma \ref{div}. Fix $s\in(0,T)$ and $N\geq1$. The map $y\mapsto
(y_{1},\dots,y_{N})$ has norm one, and $t\mapsto(H_{t}^{1},\dots,H_{t}^{N})$
is continuously differentiable with derivative $(inY_{t}^{n})_{n\leq N}$. Its
variation on the time interval $[0,s]$ is therefore:%
\[%
%TCIMACRO{\dint _{0}^{s}}%
%BeginExpansion
{\displaystyle\int_{0}^{s}}
%EndExpansion
\left(  \sum\nolimits_{n=1}^{N}n^{2}|Y_{r}^{n}|^{2}\right)  ^{1/2}%
dr\leq\mathrm{Var}_{[0,s]}(H)<+\infty.
\]
Letting $N\rightarrow\infty$, by monotone convergence and (\ref{formula}),
\[
\int_{0}^{s}\left(  \sum\nolimits_{n\geq1}n^{2}(p_{r}^{n})^{2}\right)
^{1/2}dr\leq\mathrm{Var}_{[0,s]}(H)<\infty.
\]
But, according to Lemma \ref{div}, the integrand is $+\infty$ for every
$r\in\lbrack0,s]$, on the chosen path. This contradicts Definition
\ref{def}-(ii). The same divergence on $[0,T]$ follows by restriction to any
$[0,s]$ with $0<s<T$. Strong solutions are excluded as a special case.\hfill
\end{proof}

The comparison and variation argument did not use the closed-domain constraint
in Definition \ref{def}-(iii). Alternatively, the measure decomposition in
Remark \ref{reflection} would imply $Y_{t}\in\mathrm{Dom}(\mathcal{M})$ for
almost every time. This contradicts (\ref{formula}) and Lemma \ref{div}, which
give $Y_{t}\notin\mathrm{Dom}(A),$ for every $t<T$ on a common event of
probability one.

\section{Remarks}

\begin{remark}
In both theorems $\xi(\omega)$ belongs to the domain of the operator for every
$\omega$, but almost surely $\mathbb{E}[\xi|\mathcal{F}_{t}]\notin
\mathrm{Dom}(A)$ for every $t<T$. Indeed the conditional mean has coordinates
$p_{t}^{n}$, to which Lemma \ref{div} applies directly. Define $S(s)y$ by
$(S(s)y)_{n}=e^{-ins}y_{n}$ for real $s$. These operators form a group and
preserve both $\sum_{n}|y_{n}|^{2}$ and $\sum_{n}n^{2}|y_{n}|^{2}$, even when
the latter is infinite. Strong continuity follows by dominated convergence
with bound $4|y_{n}|^{2}$ for the squared differences. For $y\in
\mathrm{Dom}(A)$ the difference quotients at zero converge to $-Ay$ since
$|(e^{-ins}-1)y_{n}|\leq|s|n|y_{n}|$. Conversely, existence of a derivative in
$\mathbb{H}$ forces its coordinates to be $-in\,y_{n}$, hence $y\in
\mathrm{Dom}(A)$. Thus $S(s)=e^{-sA}$, so the candidate
\[
Y_{t}=e^{-(T-t)A}\mathbb{E}\left[  \xi~|~\mathcal{F}_{t}\right]
\]
never enters the domain before $T$. For each fixed terminal point
$x=\xi(\omega)$, $y(t)=S(T-t)x$ has at most one nonzero coordinate, satisfies
$y^{\prime}(t)=Ay(t)$ and ends at $x$. Its norm is constant and at most one,
so choosing the zero normal gives a classical solution of the deterministic
inclusion as well. This pathwise construction uses the terminal point in
advance, whereas the BSDE requires adaptedness.

For the linear equation the candidate is the first component of a mild
solution. Indeed, write $m_{t}=\mathbb{E}\left[  \xi~|~\mathcal{F}_{t}\right]
=m_{0}+\int_{0}^{t}V_{r}dB_{r}$ in its continuous version, and put
$Z_{r}=S(T-r)V_{r}$. Then $\mathbb{E}\left[  \int_{0}^{T}|Z_{r}|^{2}dr\right]
\leq\mathbb{E}\left[  \left\vert \xi\right\vert ^{2}\right]  $. The group law
gives $S(r-t)Z_{r}=S(T-t)V_{r}$ for $r\geq t$, and it follows%
\[
Y_{t}=S(T-t)m_{t}=S(T-t)\xi-\int_{t}^{T}S(r-t)Z_{r}dB_{r}.
\]
This identity does not require $AY_{t}$ to exist. We make no appeal to a
notion of mild solution for the nonlinear inclusion.
\end{remark}

\begin{remark}
[Graph norm and a sufficient condition]\label{sharp} The terminal value takes
all its values in $\mathrm{Dom}(A)$, but it is not integrable in the graph
norm. Indeed, since $\beta_{0}=0$, the density of $\beta_{T}$ is at least
$\kappa_{0}=(2\pi T)^{-1/2}e^{-1/(2T)}$ on $[0,1]$, and
\[
\mathbb{E}\left[  \left\vert A\xi\right\vert \right]  =\sum_{n\geq
1}n\mathbb{P}(\beta_{T}\in I_{n})\geq\kappa_{0}\sum_{n\geq1}n\ell_{n}%
=c\kappa_{0}\sum_{n\geq1}\frac{1}{\sqrt{n}}=+\infty.
\]
For comparison, let $X\in L^{2}(\Omega,\mathcal{F}_{T},\mathbb{P};\mathbb{H})$
and write $m_{t}=\mathbb{E}\left[  X~|~\mathcal{F}_{t}\right]  =m_{0}+\int
_{0}^{t}V_{r}dB_{r}$. A sufficient condition for a square integrable strong
solution with terminal value $X$ is%
\begin{equation}
\mathbb{E}\left[  \int_{0}^{T}\sum_{n\geq1}n^{2}|m_{t}^{n}|^{2}dt\right]
<+\infty. \label{reg}%
\end{equation}
Indeed, put $Y_{t}=S(T-t)m_{t}$, $Z_{t}=S(T-t)V_{t}$ and $h_{t}=S(T-t)Am_{t}$
wherever $m_{t}\in\mathrm{Dom}(A)$, with $h_{t}=0$ elsewhere. This exceptional
set has product measure zero by (\ref{reg}). The density is progressive by
finite-coordinate approximation.

Set $H_{t}=\int_{0}^{t}h_{r}dr$. Strong continuity and Doob's inequality give
continuous $Y$ with $\mathbb{E}\left[  \sup_{t}\left\vert Y_{t}\right\vert
^{2}\right]  \leq4\mathbb{E}\left[  |X|^{2}\right]  $. Isometry gives
$\mathbb{E}\left[  \int_{0}^{T}|Z_{t}|^{2}dt\right]  \leq\mathbb{E}\left[
|X|^{2}\right]  $. By (\ref{reg}) the drift integral exists in $\mathbb{H}$.
Applying the product rule to each coordinate as in Lemma \ref{trunc} proves
(\ref{fwd}) simultaneously in all coordinates and hence in $\mathbb{H}$. Thus
$(Y,H,Z)$ solves the linear problem with $Y_{T}=X$. If $\left\vert
X\right\vert \leq1$, conditional Jensen and continuity give $\left\vert
Y_{t}\right\vert \leq1$ for all times, so the same triple solves the inclusion
with zero normal component.

In particular, $X\in\mathrm{Dom}(A)$ almost surely and $\mathbb{E}\left[
\left\vert AX\right\vert ^{2}\right]  <\infty$ suffice for (\ref{reg}), by
conditional Jensen in each coordinate and summation. The left-hand side is
then at most $T\mathbb{E}\left[  \left\vert AX\right\vert ^{2}\right]  $.

Even $\mathbb{E}\left[  \left\vert AX\right\vert \right]  <+\infty$ is not
necessary. To see this, choose an $\mathcal{F}_{T/2}$-measurable integer $J$
with $\mathbb{P}(J=n)=1/(n(n+1))$, using quantiles of $\beta_{T/2}$. Put
$s_{n}:=T-T/(2n^{2})$ and
\[
X:=\sum_{n\geq1}\mathbf{1}_{\{J=n\}}\mathrm{sgn}(\beta_{T}-\beta_{s_{n}%
})\mathbf{u}_{n}.
\]
Then $\left\vert X\right\vert =1$ almost surely and $\mathbb{E}\left[
\left\vert AX\right\vert \right]  =\mathbb{E}\left[  J\right]  =\sum_{n\geq
1}1/(n+1)=+\infty$. Since $\{J=n\}\in\mathcal{F}_{s_{n}}$ and the sign is
independent of $\mathcal{F}_{s_{n}}$ and with mean zero, the tower property
gives $m_{t}^{n}=0$, for $t\leq s_{n}$. For $t>s_{n}$ conditional Jensen gives
$\mathbb{E}\left[  \left\vert m_{t}^{n}\right\vert ^{2}\right]  \leq
\mathbb{P}(J=n)$. Apply Tonelli and we obtain%
\[
\mathbb{E}\left[  \int_{0}^{T}\sum\nolimits_{n\geq1}n^{2}|m_{t}^{n}%
|^{2}dt\right]  \leq\sum_{n\geq1}n^{2}(T-s_{n})\mathbb{P}(J=n)=\frac{T}{2}.
\]
Thus this terminal variable admits strong solutions for both operators.
\end{remark}

\begin{remark}
The candidate in Theorem \ref{T2} stays in the open unit ball before $T$.
Indeed, by the strict Gaussian bound following (\ref{p}),%
\[
|Y_{t}|=\left(
%TCIMACRO{\dsum \nolimits_{n\geq1}}%
%BeginExpansion
{\displaystyle\sum\nolimits_{n\geq1}}
%EndExpansion
(p_{t}^{n})^{2}\right)  ^{1/2}\leq\sum_{n}p_{t}^{n}<1,\quad\quad t<T.
\]
At $T$ we have $\left\vert \xi\right\vert =1$ with positive probability, for
instance on $\{\beta_{T}\in I_{1}\}$. By Remark \ref{reflection}, if a
solution existed, its normal measure could therefore be supported only at $T$.
Its absolutely continuous part cannot charge a singleton, and the singular
part has no atom because $H$ is continuous. Hence reflection cannot remove the obstruction.
\end{remark}

\begin{remark}
[The link to the Fitzpatrick functional]For either $\mathcal{M}=A$ or
$\mathcal{M}=\mathcal{A}$, let $\hat{J}$ be the functional defined by
R\u{a}\c{s}canu, Rotenstein \cite[(22)]{RR}, with $R=1$, that is, with
terminal ball $F=F_{1}=\{\eta:\Vert\eta\Vert_{2}\leq1\}$ in $L^{2}%
(\Omega,\mathcal{F}_{T},\mathbb{P};\mathbb{H})$, where $\Vert\eta\Vert_{2}%
^{2}=\mathbb{E}|\eta|^{2}$. Since $\left\vert \xi\right\vert \leq1$, we have
$\xi\in F_{1}$, as required in \cite[Proposition 2.18]{RR}. The constraint
requires $\eta\in F$, square integrable progressive processes $Y,h$, and
\[
Y_{t}=\mathbb{E}\left[  \eta-\int_{t}^{T}h_{s}ds~|~\mathcal{F}_{t}\right]  .
\]
The continuous version is understood. Denote by $G(Y,h)$ the Fitzpatrick
function of the realization of $\mathcal{M}$ on $\Lambda_{\mathbb{H}}%
^{2}(0,T)$ at $(Y,h)$, minus $\mathbb{E}\int_{0}^{T}\langle Y_{t},h_{t}\rangle
dt$. Equivalently,%
\[
G(Y,h)=\sup_{(U,V)}\mathbb{E}\int_{0}^{T}\langle Y_{t}-U_{t},V_{t}%
-h_{t}\rangle\,dt,
\]
where $U,V$ are square integrable progressive processes with $V_{t}%
\in\mathcal{M}(U_{t})$ almost everywhere. By \cite[Proposition 2.18-(a)]{RR},
$G\geq0$. If $h_{t}\in\mathcal{M}(Y_{t})$ almost everywhere, then $G(Y,h)=0$.
Monotonicity makes each integrand nonpositive, and $(U,V)=(Y,h)$ gives zero.

Writing $(\cdot,\cdot)_{2}$ for the terminal space inner product, the terminal
contribution to $\hat{J}$ is $(\eta,\eta-\xi)_{2}+\Vert\xi-\eta\Vert_{2}.$ For
the truncated triples the constraint follows by conditioning their equation,
and (\ref{HN}) gives $G\left(  Y^{(N)},h^{(N)}\right)  =0$ for both operators.
Since $\xi^{N}$ is the orthogonal projection of $\xi$ onto the first $N$
coordinates, $\left(  \xi^{N},\xi^{N}-\xi\right)  _{2}=0$. Hence%
\[
\hat{J}\left(  \xi^{N},Y^{(N)},h^{(N)}\right)  =\Vert\xi-\xi^{N}\Vert
_{2}=\left[  \mathbb{P}\left(  \beta_{T}\in\bigcup_{n>N}I_{n}\right)  \right]
^{1/2}\longrightarrow0.
\]
Since $G\geq0$ and the terminal contribution is at least $\Vert\eta-\xi
\Vert_{2}^{2}\geq0$, we have $\hat{J}\geq0$, and the constrained infimum is
therefore zero. Suppose that $\hat{J}(\eta,Y,h)=0$ for some admissible triple.
The lower bound $\Vert\eta-\xi\Vert_{2}^{2}$ forces $\eta=\xi$, and, by
\cite[Proposition 2.18-(b)]{RR}, $h_{t}\in\mathcal{M}(Y_{t})$ almost
everywhere. By \cite[Proposition 2.18-(c)]{RR}, with $Z_{s}=D_{s}(\xi,h)$ in
the notation of that paper, the triple $\left(  Y,\int_{0}^{\cdot}%
h_{s}\,ds,Z\right)  $ would be a strong solution in our notation. This
contradicts Theorem \ref{T1} or \ref{T2}. Thus the constrained infimum is not attained.
\end{remark}

\bigskip

\textit{Funding}. This research did not receive funding.\bigskip

\textit{Declaration on the use of AI tools}\textbf{.} The mathematical
problem, the main ideas underlying the approach, and the construction of the
operators and the terminal value are due to the authors and are part of their
ongoing research interests. The structure of the article was also created by
the authors. Claude (Anthropic) was used as an auxiliary useful tool in
checking mathematical arguments and reviewing parts of the manuscript. The
authors have critically assessed and independently created and verified the
mathematical content and take full responsibility for the results and the
entire manuscript.

\end{document}